\documentclass[11pt,a4paper]{article}
\usepackage[margin=3cm,footskip=30pt]{geometry}
\usepackage[T1]{fontenc}
\usepackage{lmodern}
\usepackage{amsmath,amsthm,amssymb,mathtools}
\usepackage{microtype}
\usepackage{indentfirst,enumitem,needspace,etoolbox}
\usepackage{tikz,booktabs}
\usepackage{hyperref}
\usepackage{bookmark}
\usepackage[all]{hypcap}
\hypersetup{
  colorlinks=true,linkcolor=blue,citecolor=red,urlcolor=blue,
  bookmarksnumbered=true
}

\makeatletter
\renewcommand{\section}{\@startsection{section}{1}{\z@}%
  {2.46ex plus .6ex minus .2ex}{1.2ex plus .2ex}%
  {\normalfont\large\bfseries\centering}}
\renewcommand{\subsection}{\@startsection{subsection}{2}{\z@}%
  {2ex plus .5ex minus .2ex}{.8ex plus .2ex}%
  {\normalfont\normalsize\bfseries}}
\makeatother
\renewenvironment{abstract}{%
  \vspace{-6pt}%
  \begin{center}\normalfont\bfseries\abstractname\vspace{-5pt}\end{center}%
  \begin{list}{}{%
    \setlength{\leftmargin}{36pt}\setlength{\rightmargin}{36pt}%
    \setlength{\listparindent}{1.5em}\setlength{\itemindent}{1.5em}%
    \setlength{\parsep}{0pt}\setlength{\topsep}{0pt}}%
  \item\relax\normalfont
}{\end{list}\vspace{3.2pt}}
\theoremstyle{plain}
\newtheorem{theorem}{Theorem}[section]
\newtheorem{lemma}[theorem]{Lemma}
\newtheorem{proposition}[theorem]{Proposition}
\newtheorem{corollary}[theorem]{Corollary}
\newtheorem{claim}[theorem]{Claim}
\theoremstyle{definition}
\newtheorem{example}[theorem]{Example}
\apptocmd{\thebibliography}{%
  \setlength{\itemsep}{1pt plus .5pt minus .7pt}%
  \setlength{\parsep}{0pt}\setlength{\parskip}{0pt}}{}{}
\newcommand{\casehead}[1]{\par\smallskip\noindent\textbf{#1.}\enspace}
\newcommand{\ds}{\delta^*}
\newcommand{\RN}{\mathrm{RN}}
\newcommand{\papertitle}{Sharp degree sums for Hamilton cycles in large oriented graphs}
\hypersetup{pdftitle={\papertitle},pdfauthor={}}

\begin{document}

\title{Sharp degree sums for Hamilton cycles in large oriented graphs}
\author{}
\date{}
\author{Gengtao Liu \quad Ke Zhao\thanks{Corresponding author: zk01gt@163.com}  \quad	 \\\small{School of Mathematics and Statistics, Ningxia University, Yinchuan, 750021, China}\\ }
\maketitle

\begin{abstract}
Let $\delta(G)$, $\delta^+(G)$ and $\delta^-(G)$ denote the
minimum degree, outdegree and indegree of an oriented graph $G$,
respectively. H\"aggkvist conjectured that every such graph of
order $n$ with $\delta(G)+\delta^+(G)+\delta^-(G)>(3n-3)/2$
contains a Hamilton cycle. Kelly, K\"uhn and Osthus proved an asymptotic version of this
conjecture for large oriented graphs. The main result of this paper
states that every sufficiently large oriented graph $G$ of order
$n$ with $\delta(G)+\delta^+(G)+\delta^-(G)\ge
\lfloor(3n-4)/2\rfloor$ contains a Hamilton cycle if and only if
$G$ is strong and has a cycle factor. In particular, the bounds
$\lfloor(3n-4)/2\rfloor+1$ and $\lceil(3n-4)/2\rceil$ on the
degree sum guarantee a Hamilton cycle in arbitrary and strong
oriented graphs, respectively. Both bounds are sharp for every
sufficiently large $n$. This confirms H\"aggkvist's conjecture for
sufficiently large $n$.
\end{abstract}



\section{Introduction}\label{intro}

An oriented graph is a digraph obtained by orienting the edges of
a simple graph. A Hamilton cycle in a digraph $G$ is a directed
cycle containing all vertices of $G$. For an oriented graph $G$,
let $\delta(G)$, $\delta^+(G)$ and $\delta^-(G)$ denote the minimum
degree, minimum outdegree and minimum indegree of $G$, respectively.
Let $\ds(G)=\delta(G)+\delta^+(G)+\delta^-(G)$ and
$\delta^0(G)=\min\{\delta^+(G),\delta^-(G)\}$.

H\"aggkvist~\cite{H} conjectured that every oriented graph $G$ of
order $n$ with $\ds(G)>(3n-3)/2$ contains a Hamilton cycle
(see also~\cite[Conjecture~2]{KKO},
\cite[Conjecture~14]{KO} and~\cite[Conjecture~8.1]{CCDOW}).
Kelly, K\"uhn and Osthus~\cite[Theorem~3]{KKO} proved that, for
every real $\varepsilon>0$, every sufficiently large oriented
graph $G$ of order $n$ with $\ds(G)\ge(3/2+\varepsilon)n$
contains a Hamilton cycle. Chang, Cheng, Dai, Ouyang and
Wang~\cite[Theorem~1.4]{CCDOW} proved that every sufficiently
large oriented graph $G$ of order $n$ with
$d_G^+(u)+d_G^-(v)\ge(3n-3)/4$ for all distinct vertices
$u,v$ with $uv\notin A(G)$ contains a Hamilton cycle.

A digraph is strong if there exists an $(u,v)$-path for every
ordered pair of distinct vertices $u,v$. A cycle factor is a
collection of vertex-disjoint cycles whose vertex sets partition
$V(G)$. Both strong connectivity and the existence of a cycle
factor are necessary for Hamiltonicity. The following theorem
shows that these conditions are also sufficient under a degree
sum condition weaker than that in H\"aggkvist's conjecture.
For every positive integer $n$, let $T(n)=\lfloor(3n-4)/2\rfloor$.

\begin{theorem}\label{main}
Let $G$ be an oriented graph of sufficiently large order $n$ with
$\ds(G)\ge T(n)$. Then $G$ contains a Hamilton cycle if and only
if $G$ is strong and has a cycle factor.
\end{theorem}

Example~\ref{seven} shows that Theorem~\ref{main} fails for
some small orders. The following corollary confirms
H\"aggkvist's conjecture for sufficiently large oriented graphs.

\begin{corollary}\label{sharp}
Let $G$ be an oriented graph of sufficiently large order $n$.
Then $G$ contains a Hamilton cycle if either of the following holds.
\begin{itemize}
\item[(i)] $\ds(G)\ge T(n)+1$.
\item[(ii)] $G$ is strong and $\ds(G)\ge\lceil(3n-4)/2\rceil$.
\end{itemize}
Both bounds are best possible for every such $n$.
\end{corollary}

For odd $n$, the bound in Corollary~\ref{sharp}(i) is one less
than the bound in H\"aggkvist's conjecture. For even $n$, strong
connectivity permits the bound in Corollary~\ref{sharp}(i) to be
reduced by one. The following constructions show sharpness.

For each integer $h\ge1$, let $T_h$ be a tournament obtained by
cyclically ordering $h$ vertices, adding all arcs from each vertex
to the next $\lfloor(h-1)/2\rfloor$ vertices and orienting every
remaining pair arbitrarily. Thus both degrees of every vertex of
$T_h$ belong to $\{\lfloor(h-1)/2\rfloor,\lceil(h-1)/2\rceil\}$.
Let $j,k$ be positive integers with $j+k=n$ and $j$ odd. The
tournament $G$ obtained from disjoint copies of $T_j$ and $T_k$ by
adding all arcs from $V(T_j)$ to $V(T_k)$ is not strong and
$\ds(G)=n-1+\lfloor(j-1)/2\rfloor+\lfloor(k-1)/2\rfloor=T(n)$.

Let $h\ge3$ and $t\ge1$ be integers. Fix a vertex $d\in V(T_h)$.
Obtain an oriented graph $G$ by adding an independent set $X$ of
$t$ vertices to $T_h$, all arcs from $X$ to $d$ and all arcs from
$V(T_h)\setminus\{d\}$ to $X$. Since $T_h$ contains a directed
Hamilton cycle, $G$ is strong. At least $\lceil h/2\rceil$ vertices of $T_h$ have indegree
$\lfloor(h-1)/2\rfloor$, so one such vertex is different from $d$.
Hence $\delta(G)=h$, $\delta^+(G)=1$,
$\delta^-(G)=\lfloor(h-1)/2\rfloor$ and
$\ds(G)=\lceil3h/2\rceil$. If $t=2$, then
$\ds(G)=\lceil(3n-4)/2\rceil-1$, but the two vertices in $X$
have the same unique outneighbour. Thus $G$ has no cycle factor.
If $t=1$ and $n=2m$, then $\ds(G)=T(n)+1$. For the unique
$x\in X$ and a vertex $u\in V(T_h)\setminus\{d\}$ of minimum
indegree in $T_h$, $xu\notin A(G)$ and
$d_G^+(x)+d_G^-(u)=m<(6m-3)/4$. Thus the degree sum condition
of Corollary~\ref{sharp}(i) does not imply the condition
in~\cite[Theorem~1.4]{CCDOW}.

In the proof of Theorem~\ref{main}, low-degree vertices are
covered by paths with prescribed endpoint constraints. In the
case of linear minimum semidegree, a sparse directed cut and an
auxiliary directed multigraph on two vertices provide a cyclic
ordering of paths. The path contractions used in this argument
are related to those in~\cite[Section~6]{KKeO} and
\cite[Section~7]{CCDOW}.

Section~\ref{tools} contains notation and preliminary results.
Section~\ref{mainproof} contains the proof of Theorem~\ref{main}.
The proof of Corollary~\ref{sharp} is given in
Section~\ref{corproof}. Appendices~\ref{near} and~\ref{finite}
establish Corollary~\ref{sharp}(i) for $3\le n\le10$.

\section{Notation and preliminaries}\label{tools}

Notation not defined here is as in Bang-Jensen and Gutin~\cite{BG}.
For every integer $t\ge1$, let $[t]=\{1,\ldots,t\}$, and let
$[0]=\varnothing$.
Digraphs have no loops or parallel arcs, but may contain directed
cycles of length two. All paths and cycles are directed. For a
digraph $F$, $V(F)$ and $A(F)$ denote the vertex set and arc set
of $F$, respectively. For $U\subseteq V(F)$, let $F[U]$ denote
the subdigraph induced by $U$ and let $F-U=F[V(F)\setminus U]$.
For $a\in A(F)$, let $F-a$ denote the digraph obtained by
deleting $a$, and write $\bar U=V(F)\setminus U$.

For $v\in V(F)$ and $U\subseteq V(F)$, $N_U^+(v)$ and $N_U^-(v)$
denote the outneighbours and inneighbours of $v$ in $U$, and
$d_U^\pm(v)=|N_U^\pm(v)|$. Let $N_F^\pm(v)=N_{V(F)}^\pm(v)$
and $d_F^\pm(v)=|N_F^\pm(v)|$. The degree of $v$ is
$d_F(v)=d_F^+(v)+d_F^-(v)$. For $U,W\subseteq V(F)$, let
$e_F(U,W)=|\{uv\in A(F):u\in U,\ v\in W\}|$ and
$e_F(U)=e_F(U,U)$. For disjoint $U,W$, write $U\to W$ if
$uw\in A(F)$ for every $u\in U$ and $w\in W$. A singleton
is identified with the corresponding vertex in this notation.
Let $N_F^+(U)=\bigcup_{u\in U}N_F^+(u)$ and let $\alpha(F)$
denote the independence number of $F$. Subscripts are omitted
when the ambient digraph is clear.

For a path $P$ and vertices $u,v\in V(P)$ with $u$ preceding
$v$ or $u=v$, let $P[u,v]$ denote the subpath from $u$ to $v$.
For a cycle $C$ and $u,v\in V(C)$, let $C[u,v]$ denote the
directed interval from $u$ to $v$ (the singleton $u$ if $u=v$).
For vertex-disjoint paths $P,Q$, write $PQ$ for the
concatenated path when the terminal vertex of $P$ dominates
the initial vertex of $Q$. Vertices can be regarded as singleton
paths, and an empty subpath has empty vertex set. A path cover
of $F$ is a collection $\mathcal P$ of vertex-disjoint paths with
$\bigcup_{P\in\mathcal P}V(P)=V(F)$. The length of a path or
cycle is the number of arcs.

For an oriented graph $G$ of order $n$, write
$\delta=\delta(G)$, $p=\delta^+(G)$, $q=\delta^-(G)$ and
$r=n-1-\delta(G)$. Thus each vertex of $G$ has at most $r$
nonneighbours and $\alpha(G)\le r+1$. A pair of nonadjacent
vertices is called a missing edge. As $p+q$ is an integer,
\begin{equation}\label{pq}
 \ds(G)\ge T(n)\iff p+q\ge(n-3)/2+r,\qquad
 \ds(G)>T(n)\iff p+q\ge\lfloor n/2\rfloor+r .
\end{equation}

\subsection{Degree estimates and cycle factors}\label{cuts}

Since $G$ is oriented, $p+q\le\delta$ and
$e(U)\le\binom{|U|}2$ for every nonempty $U\subseteq V(G)$.
Averaging out- and indegrees over $U$ gives
\begin{equation}\label{mean}
 p\le\frac{|U|-1}{2}+\frac{e(U,\bar U)}{|U|},\qquad
 q\le\frac{|U|-1}{2}+\frac{e(\bar U,U)}{|U|}.
\end{equation}
Let $U,W,Z$ be a partition of $V(G)$ such that $U,W$ are
nonempty and $e(U,W)=0$. Applying~\eqref{mean} to $U$ and $W$,
respectively, yields
\begin{equation}\label{separator}
 p+q\le(|U|+|W|-2)/2+2|Z|=n/2-1+3|Z|/2.
\end{equation}

For nonempty $S,T\subseteq V(G)$, let $m=e(S,T)$ and set
\begin{equation}\label{parts}
 A=S\setminus T,\quad B=S\cap T,\quad C=T\setminus S,\quad
 D=V(G)\setminus(S\cup T).
\end{equation}
Let $x=|A|$, $y=|B|$, $z=|C|$ and $w=|D|$. Since
$e(A,V(G)\setminus A)\le xw+m$, $e(V(G)\setminus C,C)\le zw+m$
and $e(B)\le m$, it follows that
\begin{equation}\label{four}
 p\le w+\frac{x-1}2+\frac mx,\quad
 q\le w+\frac{z-1}2+\frac mz,\quad
 \delta\le n-y+\frac{2m}y ,
\end{equation}
whenever the denominators are positive. If $x=0$, then
$S=B\ne\varnothing$ and $p\le w+m/y$. Reversing all arcs and
interchanging $S$ and $T$ gives $q\le w+m/y$ if $z=0$.

The following form of Hall's theorem is used to obtain cycle
factors and path covers.

\begin{lemma}\label{hall}
\textup{(Hall~\cite[Theorem~4.11.3]{BG})}
Let $H$ be a bipartite graph with parts $X,Y$. Then $H$ has a
matching saturating $X$ if and only if $|N_H(U)|\ge|U|$ for
every $U\subseteq X$, where $N_H(U)$ is the set of neighbours
of $U$ in $Y$.
\end{lemma}

\begin{proposition}\label{cutprop}
Let $G$ be an oriented graph of order $n\ge3$.
\begin{itemize}
\item[(i)] If $\ds(G)\ge T(n)+1$, then $G$ is strong and has a cycle factor.
Under the same degree condition, for every $Z\subseteq V(G)$
such that $G-Z$ has at least two vertices and is not strong,
$3|Z|\ge2r+1$.
\item[(ii)] If $n$ is even, $G$ is strong, $\ds(G)\ge T(n)$ and $G$ has no
cycle factor, then $n\in\{4,6,8,12\}$. Each of these orders occurs.
\end{itemize}
\end{proposition}
\begin{proof}
Suppose that $Z\subseteq V(G)$ and that $G-Z$ is not strong
and has at least two vertices. Let $U$ be the vertex set of a
sink strong component of $G-Z$ and let $W=V(G)\setminus(U\cup Z)$.
If $\ds(G)\ge T(n)+1$, combining~\eqref{separator} and~\eqref{pq}
gives $3|Z|\ge2r+1$. In particular, if $G$ is not strong,
then choosing $Z=\varnothing$ gives a contradiction.

Suppose that $G$ has no cycle factor. Form the bipartite graph
on two copies of $V(G)$, with an edge $u_1v_2$ if
$uv\in A(G)$. A perfect matching is equivalent to a cycle
factor of $G$. By Lemma~\ref{hall}, there is a nonempty
$S\subseteq V(G)$ with $|N_G^+(S)|<|S|$. Let
$T=V(G)\setminus N_G^+(S)$. For $A,B,C,D$ as in~\eqref{parts},
$m=0$ and $h=y-w=|S|-|N^+(S)|\ge1$.
Let $j=|\{J\in\{A,C\}:J\ne\varnothing\}|$.
If $j=0$, then $\ds(G)\le2\delta\le2w=n-h<(3n-4)/2$.
If $j\ge1$, then by~\eqref{four},
\begin{equation}\label{hallcut}
 \ds(G)\le n-y+2w+(x+z-j)/2=3n/2-(3h+j)/2\le(3n-4)/2 .
\end{equation}
In both cases $\ds(G)<T(n)+1$. This proves (i).

Suppose next that $n$ is even, $G$ is strong, $\ds(G)\ge T(n)$
and $G$ has no cycle factor. Equality in~\eqref{hallcut} forces
$h=j=1$. By reversing all arcs and interchanging $S,T$ if
necessary, assume $x=0$ and $z>0$. Then $y=w+1$, $p=w\ge1$ and $q=w+(z-1)/2$ by equality
in~\eqref{hallcut}. Since $m=0$, $B$ is independent and
$e(B,V(G)\setminus D)=0$. The equality $p=w$ forces
$B\to D$, while equality in the bound on $q$ forces
$D\to C$ and $G[C]$ to be a regular tournament.
Averaging indegrees over $B$ and $D$ gives
\[
 q=w+(z-1)/2\le\min\{z,w+1+(w-1)/2\}.
\]
Consequently $2w-1\le z\le w+2$. Since $z$ is odd,
$(w,z)\in\{(1,1),(1,3),(2,3),(3,5)\}$ and
$n=2w+1+z\in\{4,6,8,12\}$.

Conversely, for each such pair $(w,z)$, take an independent
set $B$ of size $w+1$, a copy of $T_w$ on $D$ and a regular
tournament on $C$ of order $z$. Add all arcs in
$B\to D\to C\to B$. The resulting graph is strong and
$|N^+(B)|=|B|-1$. The inequalities $2w-1\le z\le w+2$
give $\delta=w+z$, $p=w$, $q=w+(z-1)/2$ and $\ds(G)=T(n)$.
\end{proof}

The following special case of Yeo's irreducible cycle subdigraph
theorem is used for multipartite oriented graphs.

\begin{lemma}\label{yeofactor}
\textup{(Yeo~\cite{Yeo}; see~\cite[Theorem~6.6.20]{BG})}
Let $F$ be a semicomplete multipartite digraph that has a cycle
factor but no Hamilton cycle. Let $\mathcal C$ be a cycle factor
of $F$ with the minimum number of cycles. Then there exist
$C\in\mathcal C$ and a partite set $P$ of $F$ such that for
every arc $vu$ from $V(F)\setminus V(C)$ to $V(C)$,
$v^+,u^-\in P$, where $v^+$ and $u^-$ denote the successor
and predecessor of $v$ and $u$ on the cycles of $\mathcal C$.
\end{lemma}
\begin{proof}
Apply~\cite[Theorem~6.6.20(a),(b)]{BG} with $X=V(F)$ and
choose $C$ as the first cycle in the resulting ordering.
Every arc entering $V(C)$ from a different cycle is a path
with no internal vertices. For all such arcs, $k=1$ in part (b),
so the same partite set $P=V_{q_1}$ applies, as noted at the
start of the proof of~\cite[Theorem~6.6.22]{BG}.
\end{proof}

\begin{proposition}\label{multipart}
Let $G$ be an orientation of a complete multipartite graph of order
$n\ge3$ with $\ds(G)\ge T(n)$. Then $G$ has a Hamilton cycle if and only
if it is strong and has a cycle factor. In particular this equivalence
holds for all oriented graphs with $\ds(G)\ge T(n)$ and $r\le1$.
\end{proposition}
\begin{proof}
Suppose that $G$ is strong and has a cycle factor, but contains
no Hamilton cycle. Take a cycle factor $\mathcal C$ with the
minimum number of cycles. By Lemma~\ref{yeofactor}, there exist $C\in\mathcal C$
and a partite set $P$ such that every arc $vu$ from
$V(G)\setminus V(C)$ to $V(C)$ satisfies $v^+,u^-\in P$.

Let $U=V(C)$, $W=V(G)\setminus U$, $k=|P\cap U|$ and
$\ell=|P\cap W|$. As $G$ is strong,
$1\le e(W,U)\le k\ell$, since the map
$vu\mapsto(v^+,u^-)$ is injective. Since $P$ is independent,
$k+\ell\le r+1$, $|U|\ge2k$ and $|W|\ge2\ell$. By~\eqref{mean},
\begin{equation}\label{multibound}
 p+q\le n/2-1+k\ell(1/|U|+1/|W|)\le n/2-1+(k+\ell)/2.
\end{equation}
By~\eqref{pq}, $2r-1\le k+\ell\le r+1$, whence $1\le r\le2$.
If $r=2$, equality forces $k+\ell=3$, $|U|=2k$ and
$|W|=2\ell$. One of $U,W$ has order two, contrary to the fact
that each contains a directed cycle in an oriented graph.
If $r=1$, then $k=\ell=e(W,U)=1$ and $|U|,|W|\ge3$.
Rounding down the bounds in~\eqref{mean} separately gives
$p\le(|W|-1)/2$ and $q\le(|U|-1)/2$. Thus $p+q\le n/2-1$, contradicting
\eqref{pq}. Finally, if $r\le1$, all missing edges form a
matching and $G$ is an orientation of a complete multipartite graph.
\end{proof}

\begin{example}\label{seven}
On $\{0,\ldots,6\}$ give each vertex $v$ two outgoing arcs, to
$f(v)$ and $g(v)$, as follows.
\[
\begin{array}{c|rrrrrrr}
v&0&1&2&3&4&5&6\\ \hline
f(v)&1&2&0&4&5&6&3\\
g(v)&3&5&4&1&6&0&2
\end{array}
\]
The arcs defined by $f$ and $g$ are distinct and no two are opposite. Thus $p=q=2$,
$\delta=4$ and $\ds(G)=8=T(7)$. The two cycles
$(0\,1\,2)$ and $(3\,4\,5\,6)$ of $f$ constitute a cycle
factor. The arcs $03$ and $31$ between these cycles imply
that $G$ is strong.
In any cycle factor containing $vg(v)$, the arc
$f^{-1}(g(v))g(v)$ cannot occur. Hence the cycle factor also
contains the arc $wg(w)$, where $w=f^{-1}(g(v))$.
As $f^{-1}\circ g=(0\,6\,1\,4\,5\,2\,3)$, the only factors are $f$ and
$g=(0\,3\,1\,5)(2\,4\,6)$. Neither is Hamiltonian.

To see that the order seven is smallest, note that \eqref{pq} and
$p+q\le n-1-r$ give $4r\le n+1$, so Proposition~\ref{multipart}
applies through order six. For order seven, Proposition~\ref{smallfinite} and this
example show that the general threshold is nine.
\end{example}

\subsection{Hamilton cycles and path covers}

Let $F$ be a digraph of order $m$. For $S\subseteq V(F)$
and $\nu>0$, let
$\RN_\nu^+(S)=\{v\in V(F):d_S^-(v)\ge\nu m\}$ and
$\RN_\nu^-(S)=\{v\in V(F):d_S^+(v)\ge\nu m\}$.
For real numbers $0<\nu\le\tau<1$, $F$ is a robust
$(\nu,\tau)$-outexpander if $|\RN_\nu^+(S)|\ge|S|+\nu m$
for every $S\subseteq V(F)$ with
$\tau m\le|S|\le(1-\tau)m$. If the same inequality holds for
both $\RN_\nu^+(S)$ and $\RN_\nu^-(S)$, then $F$ is a robust
$(\nu,\tau)$-expander.

The following theorem is due to K\"uhn, Osthus and
Treglown~\cite[Theorem~16]{KOT}.

\begin{theorem}\label{kot}
Let $m_0$ be a positive integer and let $\nu,\tau,\eta>0$
satisfy $1/m_0\ll\nu\le\tau\ll\eta<1$.
Every robust $(\nu,\tau)$-outexpander $F$ of order $m\ge m_0$
with $\delta^0(F)\ge\eta m$ has a Hamilton cycle.
\end{theorem}
The closed interval in the definition of robust out-expansion
suffices for the theorem as stated in~\cite{KOT}. See also
Lo and Patel~\cite[Theorem~26]{LP} for a related result for
sparse robust expanders.

The following consequence of Theorem~\ref{kot} provides a
sparse directed cut in a non-Hamiltonian digraph. All asymptotic
notation refers to sequences whose order tends to infinity.

\begin{lemma}\label{sparse}
For every fixed $\eta>0$ there exists $\tau>0$ such that, for
every sequence of non-Hamiltonian digraphs $F$ of order $m\to\infty$
with $\delta^0(F)\ge\eta m$, there exist $S,T\subseteq V(F)$
such that
\begin{equation}\label{cut}
 \tau m\le |S|\le(1-\tau)m,\quad |S|+|T|\ge m-o(m),\quad
 e_F(S,T)=o(m^2).
\end{equation}
\end{lemma}
\begin{proof}
Fix $\tau>0$ sufficiently small in terms of $\eta$.
For $j\ge1$, let $\nu_j=\tau/j$, and choose strictly increasing
integer thresholds $m_j$ for Theorem~\ref{kot} with $\nu=\nu_j$.
If $m_j\le m<m_{j+1}$, then $F$ is not a robust
$(\nu_j,\tau)$-outexpander. Choose a set $S$ witnessing this
failure and let $T=V(F)\setminus\RN_{\nu_j}^+(S)$. Then
$|S|+|T|>m-\nu_jm$ and $e_F(S,T)\le\nu_jm^2$.
As $j\to\infty$, \eqref{cut} follows.
\end{proof}

The degree estimates associated with a sparse cut are used
both for the Hamiltonicity criterion and for the structure of
a minimum-degree counterexample in Section~\ref{mainproof}.

\begin{lemma}\label{limcutlemma}
Consider a sequence of digraphs $F$ of order $m\to\infty$,
each with $o(m^2)$ pairs of opposite arcs. Suppose all but
$o(m)$ vertices have total, out- and indegrees at least
$\delta',p',q'$, respectively. Suppose $S,T\subseteq V(F)$
satisfy~\eqref{cut} for a fixed $\tau>0$, and define
$A,B,C,D$ as in~\eqref{parts}, with $F$ in place of $G$.
If $|A|/m,|B|/m,|C|/m,|D|/m$ converge to $a,b,c,d$,
respectively, then $b\ge d$ and
\begin{equation}\label{limcut}
 \delta'/m\le1-b+o(1),\qquad p'/m\le a/2+d+o(1),\qquad
 q'/m\le c/2+d+o(1).
\end{equation}
\end{lemma}
\begin{proof}
By $|S|+|T|\ge m-o(m)$, $b\ge d$. Also
$|S|,|T|=\Theta(m)$.
For each part of linear size, use the following bounds:
\[
\begin{aligned}
 \delta'|B|&\le |B|(m-|B|)+2e_F(B)+o(m^2),\\
 p'|A|&\le \binom{|A|}{2}+|A||D|+e_F(S,T)+o(m^2),\\
 q'|C|&\le \binom{|C|}{2}+|C||D|+e_F(S,T)+o(m^2).
\end{aligned}
\]
The error terms include the degrees of the $o(m)$ exceptional
vertices and all contributions from pairs of opposite arcs.
Since $e_F(B)\le e_F(S,T)=o(m^2)$, the bounds imply
\eqref{limcut} when the corresponding limiting proportion
is positive. If $b=0$, averaging total degrees over $V(F)$
gives $\delta'\le m+o(m)$. If $a=0$, then
$|V(F)\setminus T|=dm+o(m)$. Since $|S|=\Theta(m)$ and
$e_F(S,T)=o(m^2)$, averaging over $S$ gives
$p'\le dm+o(m)$. Similarly $q'\le dm+o(m)$ if $c=0$,
using $|T|=\Theta(m)$.
\end{proof}

\begin{lemma}\label{dense}
Let $\eta>0$ be fixed. Consider a sequence of digraphs $F$
of order $m\to\infty$ with $\delta^0(F)\ge\eta m$ and
$o(m^2)$ pairs of opposite arcs. Suppose all but $o(m)$
vertices have total, out- and indegrees at least $\delta',p',q'$,
respectively, where $\delta'+p'+q'\ge(3/2+\eta)m$.
Then $F$ is Hamiltonian for all sufficiently large $m$.
\end{lemma}
\begin{proof}
Suppose that infinitely many $F$ are not Hamiltonian. By
Lemma~\ref{sparse}, choose $S,T$ satisfying~\eqref{cut}
and define $A,B,C,D$ by~\eqref{parts}. Passing to a subsequence,
assume $|A|/m,|B|/m,|C|/m,|D|/m$ converge to $a,b,c,d$.
By Lemma~\ref{limcutlemma}, $b\ge d$. Adding the three
inequalities in~\eqref{limcut} and using $a+c=1-b-d$ gives
$(\delta'+p'+q')/m\le3/2+3(d-b)/2+o(1)\le3/2+o(1)$,
contrary to $\delta'+p'+q'\ge(3/2+\eta)m$.
\end{proof}

Two consequences of Lemma~\ref{dense} are used below.
If $\delta^0(F)\ge0.4m$ and $F$ has $o(m^2)$ pairs of
opposite arcs, take $\delta'=0.8m$ and $p'=q'=0.4m$.
If all but $o(m^2)$ unordered pairs carry exactly one arc,
then all but $o(m)$ vertices are nonadjacent to only $o(m)$
vertices and have degree at least $m-o(m)$. Under the
minimum semidegree hypothesis, Lemma~\ref{dense} therefore
applies if all but $o(m)$ vertices have outdegree and indegree
at least $p'$ and $q'$, with $p'+q'\ge(1/2+\eta)m$
for a fixed $\eta>0$ (use a smaller constant in the lemma).

\begin{lemma}\label{link}
Let $K$ be an oriented graph of order $m$ with
$\delta^+(K)+\delta^-(K)\ge(4/5+\eta)m$ for fixed $\eta>0$.
Let $(U_j,V_j)$, $j\in[t]$, be pairs of subsets of $V(K)$,
where $1\le t\le m$. Suppose one of the following holds.
\begin{itemize}
\item[(i)] $t=o(m)$ and $|U_j|,|V_j|\ge\zeta m$ for every
$j\in[t]$, where $\zeta>0$ is fixed.
\item[(ii)] $|V(K)\setminus U_j|,|V(K)\setminus V_j|<t/4$
for every $j\in[t]$, and for every $v\in V(K)$,
$|\{j\in[t]:v\notin U_j\}|,|\{j\in[t]:v\notin V_j\}|<t/4$.
\end{itemize}
Then for all sufficiently large $m$, $K$ has a path cover
$\{P_1,\ldots,P_t\}$ such that for every $j\in[t]$, the
initial and terminal vertices of $P_j$ belong to $U_j$ and
$V_j$, respectively.
In (i), the paths can be chosen so that $|V(P_j)|\le4$ for every $j<t$.
\end{lemma}
\begin{proof}
Suppose first that (i) holds. Let $F$ be obtained from $K$
by deleting $o(m)$ vertices, let $s=|V(F)|$ and
$d=\delta^+(F)+\delta^-(F)>4s/5$. For all distinct $u,v\in V(F)$, the digraph $F$ contains an
$(u,v)$-path of length at most three. Indeed, if there is no such path of length at
most two, then $N_F^+(u)$ and $N_F^-(v)$ are disjoint,
contain neither $u$ nor $v$, and
$|N_F^+(u)\cup N_F^-(v)|\ge d$. If
$e_F(N_F^+(u),N_F^-(v))=0$, then~\eqref{separator} applied
in $F$ implies
$d\le s/2+3(s-d)/2$, contrary to $d>4s/5$.

For each $j\in[t-1]$ successively, choose distinct unused
vertices $u\in U_j$, $v\in V_j$ and an $(u,v)$-path $P_j$
of length at most three avoiding $\bigcup_{i<j}V(P_i)$.
Since $\sum_{i=1}^{t-1}|V(P_i)|\le4(t-1)=o(m)$, the
choices are possible. Let $F=K-\bigcup_{j<t}V(P_j)$.
Add a vertex $z$ to $F$ with outneighbourhood $U_t\cap V(F)$
and inneighbourhood $V_t\cap V(F)$, both of order at least
$\zeta m/2$. The minimum out- and indegrees of $F$ each exceed
$0.3m$ for sufficiently large $m$, since their sum is at least
$(4/5+\eta)m-o(m)$ and each is at most $(m-1)/2$.
Let $F'$ be the enlarged digraph. Then $|V(F')|=m+o(m)$
and $\delta^0(F')\ge\min\{0.3,\zeta/2\}m$.
For every vertex other than $z$, take the lower bounds
$\delta'=\delta(F)$, $p'=\delta^+(F)$ and $q'=\delta^-(F)$.
Then $\delta'+p'+q'\ge2(p'+q')\ge(8/5+2\eta)m-o(m)$.
Only pairs involving $z$ can carry opposite arcs, so
Lemma~\ref{dense} applies to $F'$ for a sufficiently small
fixed positive constant in place of $\eta$. Hence $F'$ has a Hamilton cycle
$C$. The path $P_t=C-z$ has initial vertex in $U_t$ and
terminal vertex in $V_t$.

Suppose next that (ii) holds. Since each of $\delta^+(K)$
and $\delta^-(K)$ is at most $(m-1)/2$, both are greater
than $0.3m$. Since $\delta(K)\ge\delta^+(K)+\delta^-(K)$,
$\ds(K)\ge(8/5+2\eta)m$.
Thus Lemma~\ref{dense} yields a Hamilton cycle of $K$. Delete any $t$ arcs of the cycle,
obtaining a family $\mathcal Q$ of $t$ vertex-disjoint paths
covering $V(K)$. Form the bipartite graph with parts $[t]$
and $\mathcal Q$ in which $jQ$ is an edge if the initial
vertex of $Q$ lies in $U_j$ and the terminal vertex of $Q$
lies in $V_j$. Each vertex in either part has degree greater
than $t/2$ by (ii). By Lemma~\ref{hall}, the bipartite graph has a perfect
matching and hence the required path cover exists.
\end{proof}

\begin{lemma}\label{gm}
Let $\mathcal P$ be a path cover of a digraph $F$. Then $F$ has
a path cover by at most $\alpha(F)$ paths whose terminal vertices
are terminal vertices of paths in $\mathcal P$.
\end{lemma}
\begin{proof}
For each pair of opposite arcs of $F$, delete the arc not
belonging to a path in $\mathcal P$ (delete either arc if neither
belongs to a path). This preserves both $\mathcal P$ and
$\alpha(F)$. Apply the initial-vertex form of the Gallai--Milgram
theorem~\cite[Satz~(3.3), p.~184]{GM} after reversing all arcs.
Reversing the resulting paths gives the required path cover.
See also~\cite[Lemma~3]{Goe} for the version that reduces
the number of paths by one and restricts both sets of endpoints.
\end{proof}

\section{Proof of Theorem~\ref{main}}\label{mainproof}
\subsection{Proof sketch}
Take a sequence of counterexamples to Theorem~\ref{main}.
By Proposition~\ref{multipart}, $r\ge2$. If $\delta^0(G)=o(n)$,
reverse arcs if necessary to have $p=o(n)$ and let
$X=\{v\in V(G):d_G^+(v)<0.42n\}$. Then $|X|=o(n)$.
Obtain a path cover of $G[X]$ with distinct exits outside $X$,
extend the paths to the chosen exits and contract them.
Lemma~\ref{dense} gives a Hamilton cycle.

If $\delta^0(G)$ is linear in $n$, Lemmas~\ref{sparse} and
\ref{limcutlemma} give a partition into four sets. Two have
sizes differing by $o(n)$. Assign labels to path endpoints
and use a path cover represented by a balanced strong
multigraph on two vertices. Use Lemma~\ref{link} on two
reserved sets to join the paths in the order of an Euler tour.

\subsection{An auxiliary lemma}
In an induced subgraph $F$ of $G$, a path ending at $v$ has at
least $p-d_F^+(v)$ possible exits. This motivates the next lemma.

\begin{lemma}\label{boundedcover}
Let $k,r\ge2$ be integers and let $F$ be an oriented graph of
order $2k$ with $\delta^+(F)\ge k-1$ such that each vertex
has at most $r$ nonneighbours. Then $F$ has a path cover by at
most $r$ paths whose terminal vertices have outdegree $k-1$.

More generally, let $m$ be the number of missing edges of $F$.
For every $L\subseteq V(F)$ such that
$d_F^+(x)\ge |L|+\lfloor m/(r-1)\rfloor$ for every $x\in L$,
there is a path cover by at most $r$ paths whose terminal
vertices belong to $V(F)\setminus L$.
\end{lemma}
\begin{proof}
Write $d^+(v)=d_F^+(v)$. Since $\delta^+(F)\ge k-1$,
\begin{equation}\label{excess}
 \sum_{v\in V(F)}(d^+(v)-k+1)=\binom{2k}2-m-2k(k-1)=k-m .
\end{equation}
Thus $m\le k$ and $d^+(v)\le2k-1-m$ for every $v\in V(F)$.
Taking $L=\{v\in V(F):d^+(v)\ge k\}$, \eqref{excess}
gives $|L|\le k-m$ and
$|L|+\lfloor m/(r-1)\rfloor\le k$. Hence the first
assertion follows from the second.

Let $H=V(F)\setminus L$. Among all collections $\mathcal P$
of at most $r$ vertex-disjoint paths with terminal vertices in $H$,
choose one maximizing $|\bigcup_{P\in\mathcal P}V(P)|$.
Suppose that the set $U=V(F)\setminus\bigcup_{P\in\mathcal P}V(P)$
has size $u>0$ and fix $x\in U$. No initial vertex of a path
in $\mathcal P$ belongs to $N_F^+(x)$, since otherwise $x$
can be added to that path.

For $x\in L$, call $y\in N_F^+(x)$ admissible if
$y\in U\cap H$ or $y$ lies on a path in $\mathcal P$ and
the predecessor of $y$ on that path belongs to $H$. Map each
nonadmissible outneighbour $y$ of $x$ to $y$ if $y\in U$
and to the predecessor of $y$ otherwise. The map is an
injection into $L\setminus\{x\}$. Thus at least
$\lfloor m/(r-1)\rfloor+1$ outneighbours of $x$ are admissible.
For any such $y$, if $y\in U\cap H$, the path $xy$ ends in
$H$. Otherwise, splitting the path containing $y$ immediately
before $y$ and adding $xy$ to the suffix gives two paths
ending in $H$. In both cases, one additional path covers $x$.
If $x\in H$, the singleton $x$ is sufficient. By maximality,
$|\mathcal P|=r$.

No terminal vertex of a path in $\mathcal P$ dominates $x$.
Suppose to the contrary that $P\in\mathcal P$ has terminal
vertex $v$ with $vx\in A(F)$. If $x\in H$, extend $P$ by $vx$.
If there is an admissible outneighbour of $x$ outside $V(P)$,
the preceding construction, with the arc $vx$, covers $x$
without increasing the number of paths. Thus $x\in L$ and all
admissible outneighbours lie on $P$. Let $y$ be the first
admissible outneighbour of $x$ on $P$. Delete the arc of $P$
immediately preceding $y$ and form the cycle $C=P[y,v]xy$.
The prefix before $y$ ends in $H$. The predecessors of all
admissible outneighbours other than $y$, together with $v$,
belong to $H\cap V(C)$. Hence
$|H\cap V(C)|>m/(r-1)$. There is a path $Q\in\mathcal P\setminus\{P\}$
with fewer than $|H\cap V(C)|$ missing edges between $V(Q)$
and $V(C)$.

Write $Q=q_1\ldots q_s$. For $a\in V(C)$ let $a^+$ denote
the successor of $a$ on $C$. Consider inserting the path
obtained from $C$ by deleting $aa^+$ between consecutive
vertices of $Q$, beginning after $q_s$. At this position all
$a\in H\cap V(C)$ are candidates. At a position after $q_i$
and before $q_{i+1}$, a candidate $a$ satisfies
$aq_{i+1}\in A(F)$. If $q_ia^+\in A(F)$ for some candidate,
insert $C[a^+,a]$ at that position. Otherwise each candidate
either satisfies $a^+q_i\in A(F)$, yielding the candidate
$a^+$ at the previous position, or gives a missing edge
$q_ia^+$. For every position the lost candidates give distinct
missing edges. Since fewer than $|H\cap V(C)|$ missing edges
join $V(Q)$ and $V(C)$, either an insertion is possible or at
least one candidate reaches the position before $q_1$, where
no entering arc is required. The resulting path has terminal
vertex in $H$ and covers $V(Q)\cup V(C)$. Replacing $P,Q$
by the prefix of $P$ and this path contradicts maximality.

Each path in $\mathcal P$ contains a nonneighbour of $x$.
Indeed, a path containing no nonneighbour starts at an
inneighbour and ends at an outneighbour of $x$. Two consecutive
vertices $a,b$ with $ax,xb\in A(F)$ then permit inserting $x$.
Since $x$ has at most $r$ nonneighbours, each path contains
exactly one, and every vertex of $U\setminus\{x\}$ is adjacent
to $x$. This argument applies to every uncovered vertex of
every maximum family. Thus $F[U]$ is a tournament and exactly
$ru$ missing edges are incident with $U$.

For $i\in[r]$, write $P_i=A_iw_iB_i$, where $w_i$ is the
unique nonneighbour of $x$ on $P_i$, and $A_i,B_i$ are
possibly empty subpaths. The same insertion argument gives
$V(A_i)\to x\to V(B_i)$. If $B_i$ is nonempty, replace $w_i$
by $x$ on $P_i$. The resulting family is maximum with the
same terminal vertices, and $w_i$ is uncovered. Applying the
preceding argument to $w_i$ gives
$V(A_i)\to w_i\to V(B_i)$ and at least $r-1$ missing edges
from $w_i$ to the other paths. None of these missing edges
is incident with a vertex of the original $U$.  

Let $B=\bigcup_{i\in[r]}V(B_i)$. By~\eqref{excess} and
$m\ge ru$, $|B|\ge d^+(x)-u+1\ge k-u>0$.
At least one exchange is therefore possible, so
$m\ge ru+r-1$. Let $R=B$ if $x\in H$, and otherwise let $R$
be obtained from $B$ by deleting the terminal vertices of
the paths in $\mathcal P$. If $r\ge3$, then
$|B|\ge m-u\ge(r-1)(u+1)>r$. If $r=2$ and $x\in L$,
then $d^+(x)\ge m+1$ by the hypothesis on $L$ and
$|B|\ge m+2-u>2$. Hence $R\ne\varnothing$.

There is no arc from $R\cap V(B_i)$ to
$V(A_j)\cup\{w_j\}$ for any $i,j\in[r]$.
Suppose to the contrary that $ba\in A(F)$ with
$b\in R\cap V(B_i)$ and $a\in V(A_j)\cup\{w_j\}$.
If $i\ne j$, write $P_i=MN$ with $M$ ending at $b$ and
$P_j=JT$ with $T$ starting at $a$. Replace $P_i,P_j$ by
$MT$ and $JxN$. If $J$ is nonempty, the terminal vertex of
$J$ belongs to $V(A_j)$, and if $N$ is nonempty, the initial
vertex of $N$ belongs to $V(B_i)$. If $N$ is empty, $x\in H$
by the definition of $R$. Hence both new paths end in $H$.
If $i=j$, then $a\ne w_i$ since $w_i b\in A(F)$.
Write $A_i=A^-A^+$ with $A^+$ starting at $a$, and
$B_i=B^-B^+$ with $B^-$ ending at $b$. Replace $P_i$ by
$A^-w_iB^-A^+xB^+$. This is a path by
$V(A_i)\to w_i$, $ba\in A(F)$ and
$V(A_i)\to x\to V(B_i)$. If $B^+$ is empty, then
$x\in H$. In both cases a collection of at most $r$ paths
ending in $H$ covers an additional vertex, a contradiction.

Consequently every outneighbour of a vertex in $R$ belongs
to $B\cup(U\setminus\{x\})$. Since $|B\setminus R|\le r$,
averaging outdegrees over $R$ gives
\[
 k-1\le (|R|-1)/2+|B\setminus R|+u-1
 \le (|B|+r-1)/2+u-1 .
\]
By~\eqref{excess}, $d^+(x)\ge |B|$ and $(r-2)(u-1)\ge0$,
\[
 ru<m\le 2k-1-d^+(x)\le 2k-1-|B|\le r+2u-2\le ru ,
\]
a contradiction.
\end{proof}

\subsection{Proof}\label{small}

\begin{proof}
The necessity follows from the definition of a Hamilton cycle.
For the converse, suppose that there exists a sequence of strong
non-Hamiltonian oriented graphs $G$ of order $n\to\infty$
satisfying $\ds(G)\ge T(n)$ and having a cycle factor.
By Proposition~\ref{multipart}, $r\ge2$.

\casehead{Case 1: $\delta^0(G)=o(n)$}
Suppose that $\delta^0(G)=o(n)$ along a subsequence.
By reversing all arcs if necessary, assume that $p=o(n)$.
Since $q\le(n-1)/2$, \eqref{pq} gives $r\le p+1=o(n)$
and $q=n/2-o(n)$. Since
$\sum_{v\in V(G)}d_G^+(v)=\sum_{v\in V(G)}d_G^-(v)\ge nq$
and $d_G^+(v)\le n-1-q$ for every $v$, it follows that
$\sum_{v\in V(G)}(n-1-q-d_G^+(v))=o(n^2)$.
Thus $X=\{v\in V(G):d_G^+(v)<0.42n\}$ has order $o(n)$.

For $S\subseteq X$, given a path $P$ in $G[S]$ with terminal
vertex $v$, call a vertex of $N_{V(G)\setminus S}^+(v)$ an exit
of $P$.

\begin{claim}\label{exit}
For every sufficiently large $n$ in this subsequence, there
exists a path cover $\mathcal P$ of $G[X]$ and an injection
from $\mathcal P$ to $V(G)\setminus X$ mapping each path
to an exit.
\end{claim}
\begin{proof}
Suppose to the contrary that the assertion fails for infinitely
many $n$. For each such $n$, choose a smallest set $S\subseteq X$
such that $G[S]$ has no path cover with distinct exits. Let
$s=|S|>0$ and $f(v)=d^+_{V(G)\setminus S}(v)$ for $v\in S$.
The minimality of $S$ implies
\begin{equation}\label{ext}
 f(v)\le\alpha(G[S])-1\le r\qquad(v\in S).
\end{equation}
Indeed, for each $v\in S$, choose a path cover of
$G[S\setminus\{v\}]$ with distinct exits. If $v$ is the exit
of a path, extend that path to $v$. Otherwise add $v$ as a
singleton. Apply Lemma~\ref{gm} to obtain a path cover of
$G[S]$ by at most $\alpha(G[S])$ paths, retaining the assigned
exits of all terminal vertices other than $v$. Since $S$
has no path cover with distinct exits, $v$ must be a terminal
vertex and $N_{V(G)\setminus S}^+(v)$ must be contained in the
set of exits assigned to the other paths. This proves~\eqref{ext}.

Let $\rho=sr/(n-s)$. Since $s,r=o(n)$, $\rho=o(s)$ and
$\rho=o(r)$. By~\eqref{mean} applied to $V(G)\setminus S$
and~\eqref{ext}, $q\le(n-s-1)/2+\rho$. By~\eqref{pq} and
\eqref{ext},
\begin{equation}\label{inside}
 p\ge s/2-1+r-\rho,\qquad
 d_S^+(v)\ge s/2-1-\rho,\qquad d_S^-(v)\le s/2+\rho
 \quad(v\in S).
\end{equation}
In particular,
$\sum_{v\in S}f(v)/s\ge p-(s-1)/2\ge r-1/2-\rho$.

Suppose first that $\rho<1/2$. By~\eqref{ext}, there exists
$v\in S$ with $f(v)=r$ and hence $\alpha(G[S])=r+1\ge3$.
Since $G[S]$ is not a tournament, averaging and~\eqref{inside}
give
\[
 (s-3)/2<p-r\le\delta^+(G[S])<(s-1)/2 .
\]
As $p-r$ and $\delta^+(G[S])$ are integers, $s=2k$ for an
integer $k\ge2$ and $p-r=\delta^+(G[S])=k-1$.
Also $p+q\le(n-3)/2+r+\rho$, so integrality in~\eqref{pq}
implies that $n$ is odd and $\ds(G)=T(n)$.
By Lemma~\ref{boundedcover}, $G[S]$ has a path cover
$\mathcal P$ of at most $r$ paths whose terminal vertices
have outdegree $k-1$ in $G[S]$. Each such vertex $v$
satisfies $f(v)\ge p-(k-1)=r$. Hence distinct exits
can be chosen greedily for $\mathcal P$, a contradiction.

Suppose next that $\rho\ge1/2$. Then $s,r\to\infty$.
Let $L=\{v\in S:d_S^-(v)<0.43s\}$ and
$H=\{v\in S:f(v)\ge r/2\}$. By~\eqref{inside},
$\sum_{v\in S}d_S^-(v)=\sum_{v\in S}d_S^+(v)\ge
s(s/2-1-\rho)$. Hence
\[
 0.07s|L|\le s(1+2\rho),\qquad
 (r/2)|S\setminus H|\le s(1/2+\rho).
\]
Thus $|L|=o(s)$, $|L|=o(r)$ and $|S\setminus H|=o(s)$.
For every $v\in L$, successively choose
$w_v\in N_S^+(v)\cap(H\setminus L)$ distinct from the
previously chosen vertices $w_u$. By~\eqref{inside},
each choice is possible after excluding $o(s)$ vertices.
Let $F=G[S\setminus(L\cup\{w_v:v\in L\})]$. Then
$\delta^0(F)\ge0.42s$ for sufficiently large $s$.
By Lemma~\ref{dense}, $F$ contains a Hamilton cycle.
Delete the arc of the cycle leaving a vertex of
$H\cap V(F)$, which exists because $|S\setminus H|=o(s)$.
The resulting path and the paths $vw_v$, $v\in L$, form
a path cover of $G[S]$ by $|L|+1=o(r)$ paths, each with
terminal vertex in $H$. Each terminal vertex has at least
$r/2$ exits, so distinct exits can be chosen greedily,
a contradiction.
\end{proof}

By Claim~\ref{exit}, choose a path cover of $G[X]$ with
distinct exits and extend each path to the assigned exit.
Let $\mathcal P$ consist of these paths and the singleton
vertices not covered by them. Thus $|\mathcal P|=n-|X|$.
Define a digraph $F$ with $V(F)=\mathcal P$ and
$PQ\in A(F)$ if $P\ne Q$ and the terminal vertex of $P$
dominates the initial vertex of $Q$ in $G$. Every terminal
vertex lies outside $X$, and every initial vertex has
indegree at least $q$ in $G$. Since exactly $|X|$ vertices
of $G$ are not initial vertices of paths and exactly $|X|$
are not terminal vertices, $\delta^0(F)\ge0.42n-|X|-1\ge0.4n$.
At most $|X|$ paths contain more than one vertex, so at most
$|X|(n-|X|)=o(n^2)$ pairs in $F$ carry opposite arcs.
Lemma~\ref{dense} yields a Hamilton cycle in $F$. By the
definition of $F$, replacing every vertex $P$ of the cycle
by the path $P$ yields a Hamilton cycle in $G$, a contradiction.

\casehead{Case 2: $\delta^0(G)$ is linear in $n$}

By Case~1, there exists a fixed $\eta>0$ such that
$\delta^0(G)\ge\eta n$ for all sufficiently large $n$.
By Lemma~\ref{sparse}, choose $S,T\subseteq V(G)$ satisfying
\eqref{cut}. Define $A_0=S\setminus T$, $B_0=S\cap T$,
$C_0=T\setminus S$ and $D_0=V(G)\setminus(S\cup T)$.
Pass to a subsequence such that
$|A_0|/n,|B_0|/n,|C_0|/n,|D_0|/n$ converge to $a,b,c,d$,
respectively. By~\eqref{cut}, $b\ge d$. For disjoint
$U,W\subseteq V(G)$, write $U\to W$ up to $o(n)$ errors
per vertex if $d_W^+(u)=|W|-o(n)$ for every $u\in U$ and
$d_U^-(w)=|U|-o(n)$ for every $w\in W$, uniformly.

\begin{claim}\label{stability}
The limiting proportions satisfy $a,c>0$, $d=b\le1/4$ and
\begin{equation}\label{limits}
 \delta/n\to1-b,\qquad p/n\to a/2+b,\qquad q/n\to c/2+b .
\end{equation}
There exist subsets $A_*\subseteq A_0$, $B_*\subseteq B_0$,
$C_*\subseteq C_0$, $D_*\subseteq D_0$ with
$|J_0\setminus J_*|=o(n)$ for every $J\in\{A,B,C,D\}$,
satisfying the following properties.
\begin{itemize}
\item[(i)] For $J=A,C$, both degrees in $G[J_*]$
are $|J_*|/2+o(n)$ at every vertex.
\item[(ii)] If $b>0$, then
$B_*\to A_*\to D_*\to C_*\to B_*$ up to $o(n)$ errors per vertex.
Each vertex of $B_*$ has $o(n)$ neighbours in $B_0$.
\item[(iii)] If $b=0$, then $B_*=D_*=\varnothing$
and $C_*\to A_*$ up to $o(n)$ errors per vertex.
\end{itemize}
\end{claim}
\begin{proof}
By Lemma~\ref{limcutlemma}, \eqref{limcut} holds with
$(\delta',p',q')=(\delta,p,q)$, since $G$ is oriented and
every vertex satisfies these degree bounds.
Since $3/2-o(1)\le\ds(G)/n\le3/2+3(d-b)/2+o(1)$ and
$b\ge d$, equality holds in all three limiting inequalities
in~\eqref{limcut}, so $b=d$ and~\eqref{limits} holds.
As $\delta\ge p+q$,~\eqref{limits} gives
$1-b\ge1/2+b$ and hence $b\le1/4$.

If $a>0$, then
\[
 \binom{|A_0|}2-e(A_0)+|A_0||D_0|-e(A_0,D_0)
 \le\binom{|A_0|}2+|A_0||D_0|-p|A_0|+e(S,T)=o(n^2).
\]
Reversing all arcs and interchanging $S,T$ gives the
corresponding estimate for the missing edges in $C_0$ and
the missing arcs from $D_0$ to $C_0$ when $c>0$.
Suppose that $a=0$. As $p/n\to b$ and $p\ge\eta n$,
$b>0$. Since $c=1-2b\ge1/2$, the preceding estimate for
$C_0$ implies $e(C_0,D_0)=o(n^2)$. Averaging indegrees
over $D_0$ yields $q/n\le b+b/2+o(1)$, contrary to
$q/n\to c/2+b$ and $c>b$. By symmetry $c>0$.

Since $B_0\subseteq S\cap T$, $e(B_0)\le e(S,T)=o(n^2)$.
If $b>0$, the number of nonadjacent pairs between $B_0$ and
$V(G)\setminus B_0$ is at most
$|B_0|(n-|B_0|-\delta)+2e(B_0)=o(n^2)$. As
$e(S,T)=o(n^2)$, there are only $o(n^2)$ missing arcs
from $B_0$ to $A_0$ and from $C_0$ to $B_0$.
If $b=0$, then $r=o(n)$ by~\eqref{limits}. Hence there are
$o(n^2)$ nonadjacent pairs between $C_0$ and $A_0$.
Since $e(A_0,C_0)\le e(S,T)=o(n^2)$, there are only
$o(n^2)$ missing arcs from $C_0$ to $A_0$.

For every $v\in A_0$,
$d^+_{A_0}(v)\ge p-|D_0|-d_T^+(v)$.
Summing over $A_0$ and using~\eqref{limits} shows that the
sum of the deficits of $d^+_{A_0}(v)$ below $|A_0|/2$
is $o(n^2)$. Since $e(A_0)\le\binom{|A_0|}2$, the sum
of the excesses is also $o(n^2)$. The $o(n^2)$ missing
edges within $A_0$ now imply that
$\sum_{v\in A_0}|d^-_{A_0}(v)-|A_0|/2|=o(n^2)$.
The corresponding estimates for $C_0$ follow by reversing arcs.
For each vertex $v$, sum the absolute deviations of the two
internal degrees (if $v\in A_0\cup C_0$), the numbers of missing
cross arcs incident with $v$ in the required directions and
$d_{B_0}(v)$ if $v\in B_0$. The sum over all vertices is
$\xi n^2=o(n^2)$ for some $\xi\ge0$.
Delete every vertex whose contribution exceeds $\sqrt\xi n$,
and if $b=0$ also delete $B_0\cup D_0$. At most
$\sqrt\xi n+o(n)=o(n)$ vertices are deleted; every retained
vertex has contribution $o(n)$. Degrees change by at most
$o(n)$, so the resulting sets satisfy (i)--(iii).
\end{proof}

\casehead{Assignment of labels}

Assign an initial label and a terminal label from $\{1,2\}$
to each vertex of $G$. A path with initial vertex of initial
label $i$ and terminal vertex of terminal label $j$ is called
an $(i,j)$-path. Assign labels so that the singletons of
$A_0,B_0,C_0,D_0$ are $(1,1)$-, $(2,1)$-, $(2,2)$- and
$(1,2)$-paths, respectively (see Figure~\ref{states}).
After the changes of labels below, let $A,B,C,D$ denote
the sets of vertices with these four pairs of labels.

For a collection $\mathcal P$ of vertex-disjoint paths,
define an auxiliary directed multigraph on $\{1,2\}$ with
one arc from $i$ to $j$ (a loop if $i=j$) for each
$(i,j)$-path of $\mathcal P$. Thus, if the numbers of $(1,2)$- and $(2,1)$-paths are equal
and positive, the auxiliary multigraph is strong and the
indegree equals the outdegree at each vertex. Hence the
auxiliary multigraph has an Euler tour. The Euler tour gives
a cyclic ordering of $\mathcal P$ in which the terminal label
of each path equals the initial label of the next path.

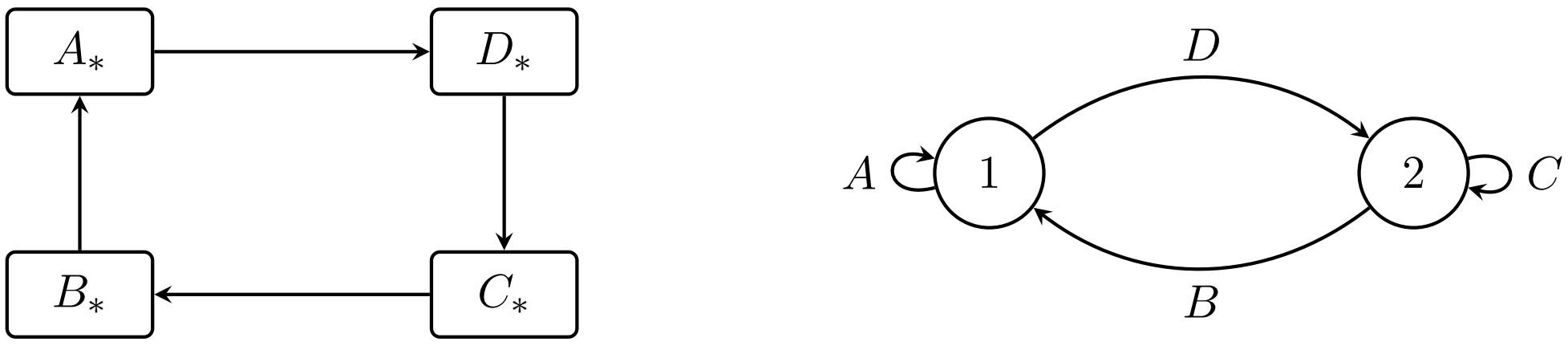
\begin{figure}[ht]
\centering
\begin{tikzpicture}[>=stealth,thick,
  part/.style={draw,rounded corners=2pt,minimum width=12mm,minimum height=7mm},
  state/.style={draw,circle,minimum size=9mm}]
\node[part] (A) at (0,1.0) {$A_*$};
\node[part] (D) at (3.5,1.0) {$D_*$};
\node[part] (C) at (3.5,-1.0) {$C_*$};
\node[part] (B) at (0,-1.0) {$B_*$};
\draw[->] (A) -- (D);
\draw[->] (D) -- (C);
\draw[->] (C) -- (B);
\draw[->] (B) -- (A);
\node[state] (one) at (7.5,0) {$1$};
\node[state] (two) at (11,0) {$2$};
\path[->] (one) edge[bend left=38] node[above] {$D$} (two)
          (two) edge[bend left=38] node[below] {$B$} (one)
          (one) edge[loop left,looseness=5] node[left] {$A$} (one)
          (two) edge[loop right,looseness=5] node[right] {$C$} (two);
\end{tikzpicture}
\caption{The four pairs in Claim~\ref{stability}(ii) ($b>0$)
and the representation of the four types of paths in the
auxiliary multigraph.}
\label{states}
\end{figure}

The difference between the number of $(2,1)$- and
$(1,2)$-paths equals the number of paths with terminal label
$1$ minus the number of paths with initial label $1$.
For the collection of all singletons this difference is
$h=|B|-|D|$. Joining two paths by an arc from a terminal
vertex of label $1$ to an initial vertex of label $2$
decreases the difference by one. Joining two paths whose
terminal and initial labels coincide preserves the difference.

Let $\lambda$ be the smallest positive element of
$\{a,b,c,\eta\}$, and let $\varepsilon=\lambda/1000$.
An initial label $i$ is admissible at $v$ if at least
$\varepsilon n$ inneighbours of $v$ have original terminal
label $i$. A terminal label $i$ is admissible at $v$ if at least
$\varepsilon n$ outneighbours of $v$ have original initial
label $i$. Each vertex has an admissible initial
and an admissible terminal label, since $\delta^0(G)\ge\eta n$.
By Claim~\ref{stability}, the original labels are admissible
at every vertex in $A_*\cup B_*\cup C_*\cup D_*$.
Replace every nonadmissible label by an admissible one.
Since $b=d$ and at most $o(n)$ labels have been changed,
$h=o(n)$. As long as a change of one admissible label to
another decreases $|h|$, make the change. The number of
changed labels is $o(n)$, since each further change reduces
$|h|$ by one.

\begin{claim}\label{repair}
There exists a path cover $\mathcal P$ of $G$ with
$\sum_{P\in\mathcal P}|A(P)|=o(n)$ such that $\mathcal P$
contains equally many $(1,2)$- and $(2,1)$-paths and at
least one of each.
\end{claim}
\begin{proof}
If $h=0$ and $B,D$ are nonempty, take all singletons.
If $h=0$ and $B=D=\varnothing$, then $b=0$. Since $G$ is
strong, there is an arc from $A$ to $C$. By
Claim~\ref{stability}(iii), $e(C,A)=acn^2+o(n^2)$, so
there is an arc from $C$ to $A$ disjoint from the first arc.
These two paths and all uncovered singletons form the required
path cover.

Suppose that $h\ne0$. Interchanging labels $1$ and $2$ in
both the original and the current assignments if necessary,
assume $h>0$. Let $S=A\cup B$, $T=B\cup C$. For
$x,y,z,w$ as in~\eqref{parts} and~\eqref{four}, $x,z\ge\lambda n/2$ and
$y=w+h$. It suffices to find $h$ joins from $S$ (terminal
label $1$) to $T$ (initial label $2$) without creating a cycle,
such that each type of path between the two labels occurs.

If $w>r$, Lemma~\ref{gm} gives a path cover of $G[B]$
by at most $\alpha(G[B])\le r+1\le w$ paths. Deleting arcs
of these paths if necessary yields exactly $w$ paths on
$B$ having altogether $h$ arcs. Each of the $w$ paths is
a $(2,1)$-path, and each of the $w$ vertices of $D$ is a
$(1,2)$-path. All other vertices are taken as singletons.
If $h=1$ and $0<w\le r$, every cycle factor of $G$ has
an arc from $S$ to $T$, since $|S|=|V(G)\setminus T|+1$.
Take such an arc as a path and all other vertices as singletons.

Suppose now that $w\le r$ and either $h\ge2$ or $h=1,w=0$.
Let $m=e(S,T)$. Since $x+z=n-2w-h$, \eqref{four}
and~\eqref{pq} give
\begin{equation}\label{repair1}
 \frac{4m}{\lambda n}\ge (1/x+1/z)m\ge r-w+(h-1)/2\ge h/4 ,
\end{equation}
where the last inequality for $h=1$ uses $r\ge2$.
For every $v\in S$, $d_T^+(v)\le2\varepsilon n$. Otherwise
at least $\varepsilon n$ vertices of $N_T^+(v)$ have original
initial label $2$ (only $o(n)$ labels changed), so changing
the terminal label of $v$ from $1$ to $2$ would decrease $h$,
contrary to the choice of labels. Similarly
$d_S^-(v)\le2\varepsilon n$ for every $v\in T$.
Thus every vertex is incident with at most $4\varepsilon n$
arcs from $S$ to $T$. Let $M$ be a maximal set of
vertex-disjoint arcs from $S$ to $T$. Every arc from $S$
to $T$ has an endpoint in an arc of $M$. By~\eqref{repair1},
$|M|\ge m/(8\varepsilon n)\ge\lambda h/(128\varepsilon)>h$.

Choose $h$ arcs from $M$ as paths of length one, and let
the remaining vertices be singletons. If $w>0$, no arc
of $M$ meets $D$, and each vertex of $D$ has type $(1,2)$.
If $w=0$, then $|B|=h$, so $M$ contains an arc from $A$
to $C$; include this arc among the chosen $h$ arcs, giving
a $(1,2)$-path. In either case the difference is now zero,
so a $(2,1)$-path also exists. Reversing the interchange
of labels, if one was made, preserves both conclusions.
\end{proof}

\casehead{Joining the paths}
Fix a path cover $\mathcal P$ as in Claim~\ref{repair}.
For each $J\in\{A,B,C,D\}$, let $J_1$ consist of those
$v\in J_*$ such that the singleton path $v$ belongs to
$\mathcal P$ and both labels of $v$ are unchanged. Since $o(n)$ labels
were changed and $\mathcal P$ has $o(n)$ arcs,
$|J_*\setminus J_1|=o(n)$. Reserve sets
$K_1\subseteq A_1$, $K_2\subseteq C_1$, with
$m_1=|K_1|=an+o(n)$ and $m_2=|K_2|=cn+o(n)$, as
specified below. By Claim~\ref{stability}(i),
$\delta^0(G[K_i])\ge m_i/2-o(m_i)$ for $i\in[2]$.

Removing the singletons of $K_1\cup K_2$ from $\mathcal P$
does not change the difference between the numbers of
$(1,2)$- and $(2,1)$-paths. Suppose that the remaining paths
have been ordered by an Euler tour of the auxiliary
multigraph. For each successive pair $P,Q$ in the cyclic
ordering with common label $i$, let $u$ be the terminal
vertex of $P$ and $v$ the initial vertex of $Q$. To join
$P$ to $Q$, a path in $G[K_i]$ with initial vertex in
$N_{K_i}^+(u)$ and terminal vertex in $N_{K_i}^-(v)$ is
required. If, for each $i\in[2]$, such paths form a path
cover of $G[K_i]$, then the union of all paths and joining
arcs is a Hamilton cycle of $G$. Lemma~\ref{link} is used
to obtain these two path covers.

Suppose that $b=0$. Take $K_1=A_1$ and $K_2=C_1$.
The other paths of $\mathcal P$ number $o(n)$, with at least
one of each of the two types $(1,2)$ and $(2,1)$. Order
them according to an Euler tour. For $i\in[2]$, all but
$o(n)$ vertices having original initial label $i$, and all
but $o(n)$ vertices having original terminal label $i$,
belong to $K_i$. By admissibility of labels, each set
$N_{K_i}^+(u)$ and $N_{K_i}^-(v)$ corresponding to a join
has size at least $\varepsilon n/2$. The hypotheses of
Lemma~\ref{link}(i) hold for $G[K_i]$ since $m_i=\Theta(n)$.
Hence $G$ contains a Hamilton cycle, a contradiction.

Suppose next that $b>0$. Let $\mathcal Q$ consist of the
paths of $\mathcal P$ other than the singletons of
$A_1\cup B_1\cup C_1\cup D_1$. Thus $|\mathcal Q|=o(n)$.
Extend the two ends of each path of $\mathcal Q$ into
$B_1\cup D_1$, using at most two unused singleton vertices
at each end. For a path with initial label $1$, let $v$
be the initial vertex. Since label $1$ is admissible at
$v$, at least $\varepsilon n$ inneighbours of $v$ belong
to $A_0\cup B_0$. All but $o(n)$ vertices of this union
belong to $A_1\cup B_1$ and are still unused. If an unused
inneighbour $z\in B_1$ exists, prepend $z$ to the path.
Otherwise choose an unused inneighbour $z\in A_1$ and an
unused inneighbour $w\in B_1$ of $z$, and prepend $wz$.
The latter choice is possible by Claim~\ref{stability}(ii).
For a path with terminal label $1$, append a vertex of
$D_1$ directly, or append two vertices in $A_1,D_1$ in
that order. For a path with initial label $2$, prepend an unused vertex
of $D_1$, or two unused vertices in $D_1,C_1$ in that order.
For a path with terminal label $2$, append an unused vertex
of $B_1$, or two unused vertices in $C_1,B_1$ in that order. At each extension only $o(n)$ vertices of the
four sets are unavailable. All joins match equal labels
and preserve the difference.

Take $K_1,K_2$ to consist of the unused vertices of
$A_1,C_1$, respectively. Retain all other paths, with the
extensions just constructed and the unused singletons of
$B_1\cup D_1$. For $i\in[2]$, let $\ell_i$ be the number
of these paths with terminal label $i$. By balance there
are also $\ell_i$ paths with initial label $i$. Since only
$o(n)$ vertices were used in the extensions, $\ell_i=bn+o(n)$.
Every terminal vertex of label $1$ belongs to $B_*$ and
every initial vertex of label $1$ belongs to $D_*$. For
label $2$ the two sets are interchanged.

For $i\in[2]$, let $t_i=\max\{0,\ell_i-m_i\}$.
It is sufficient to make $t_i$ direct joins at label $i$
before applying Lemma~\ref{link}. Reserve one unused
singleton of each type $(2,1)$ and $(1,2)$, and let
$B'\subseteq B_1$ and $D'\subseteq D_1$ consist of the
other unused singletons in $B_1$ and $D_1$. By
Claim~\ref{stability}(ii) and $|D_0\setminus D'|=o(n)$,
for every $v\in B'$,
\begin{equation}\label{direct}
 \begin{aligned}
 d^+_{D'}(v)&\ge p-|A_0|-o(n)=(b-a/2)n-o(n),\\
 d^-_{D'}(v)&\ge q-|C_0|-o(n)=(b-c/2)n-o(n).
 \end{aligned}
\end{equation}
Since $a+c=1-2b\ge2b$, if $t_1>0$ along a subsequence,
then $t_1=(b-a)n+o(n)$, $a\le b\le c$ and $t_2=o(n)$.
By~\eqref{direct}, $d_{D'}^+(v)\ge t_1+t_2+an/2-o(n)$
for every $v\in B'$. Analogously, if $t_2>0$, then
$d_{D'}^-(v)\ge t_1+t_2+cn/2-o(n)$ for every $v\in B'$.
If $t_1+t_2>0$, the preceding lower bound for one nonzero
$t_i$ implies $|D'|\ge t_1+t_2+\min\{a,c\}n/2-o(n)$.
Since $|B'|=|D'|+o(n)$, both sets contain more than
$t_1+t_2$ vertices for sufficiently large $n$. Hence one can
greedily choose $t_1$ vertex-disjoint arcs from $B'$ to
$D'$ and $t_2$ vertex-disjoint arcs from $D'$ to $B'$,
with all chosen arcs mutually vertex-disjoint. At each choice
fewer than $t_1+t_2$ vertices of $D'$ have been used, and the
relevant degree bound is larger than $t_1+t_2$.
Replace the corresponding singletons by paths of length one.

For every $i\in[2]$, the number of paths with initial label
$i$ and the number with terminal label $i$ are both
$\ell_i-t_i=\min\{\ell_i,m_i\}=\Theta(n)$.
Indeed a direct join at label $i$ removes exactly one
initial and one terminal occurrence of $i$, and changes
neither count at the other label.
The two reserved singletons guarantee that both types
$(1,2)$ and $(2,1)$ occur, so an Euler tour gives the
required cyclic ordering of the paths. For every consecutive pair $P,Q$ at label $i$, where $u$ is
the terminal vertex of $P$ and $v$ the initial vertex of $Q$,
take $U=N_{K_i}^+(u)$ and $V=N_{K_i}^-(v)$. For $i=1$, $u\in B_*$ and
$v\in D_*$; for $i=2$, $u\in D_*$ and $v\in B_*$.
By Claim~\ref{stability}(ii), each of $U,V$ misses only
$o(n)$ vertices of $K_i$. Each vertex of $K_i$ is absent
from only $o(n)$ of the sets of either kind, since all
initial vertices and all terminal vertices are distinct.
For $i\in[2]$, there are $t=\min\{\ell_i,m_i\}=\Theta(n)$
pairs, with $1\le t\le m_i$ and $o(n)<t/4$ for sufficiently
large $n$. Hence Lemma~\ref{link}(ii) applies to $G[K_i]$. The two resulting path covers
of $G[K_1]$ and $G[K_2]$ join the paths of the cyclic
ordering into a Hamilton cycle of $G$, a contradiction.
\end{proof}

\section{Proof of Corollary~\ref{sharp}}\label{corproof}
If $\ds(G)\ge T(n)+1$, Proposition~\ref{cutprop}(i) implies
that $G$ is strong and has a cycle factor. If $G$ is strong and
$\ds(G)\ge\lceil(3n-4)/2\rceil$, the only case not covered
by Proposition~\ref{cutprop}(i) is $n$ even and $\ds(G)=T(n)$.
For $n>12$, Proposition~\ref{cutprop}(ii) also implies that $G$
has a cycle factor in this case. Theorem~\ref{main} now gives a
Hamilton cycle in both cases. The constructions in
Section~\ref{intro} show that both bounds are sharp.

For sufficiently large even $n$, a non-Hamiltonian oriented graph
$G$ with $\ds(G)=T(n)$ is not strong. Taking $Z=\varnothing$
in~\eqref{separator} and using~\eqref{pq} yields $r=0$.
Let $U$ be the vertex set of a sink strong component and
$W=V(G)\setminus U$. Since $r=0$, $G$ is a tournament
and $W\to U$. By~\eqref{mean}, $p\le(|U|-1)/2$ and
$q\le(|W|-1)/2$. Since $p+q=T(n)-(n-1)=n/2-1$,
both bounds hold with equality. Thus $G[U]$ and $G[W]$ are
regular tournaments.

\section{Concluding remarks}
Theorem~\ref{main} characterizes Hamiltonicity at the degree
sum threshold $T(n)$ for sufficiently large oriented graphs.
Example~\ref{seven} shows that the characterization does not hold for every order,
while Corollary~\ref{sharp}(i) holds for $3\le n\le10$ by
Proposition~\ref{smallfinite}. The proof gives no explicit
order threshold. It is natural to ask whether
Corollary~\ref{sharp}(i) holds for every $n\ge3$.

\appendix

\section{A longest cycle misses at most one vertex}\label{near}

In both appendices $p$ and $q$ are integer lower bounds on
$\delta^+(G)$ and $\delta^-(G)$, respectively; as before,
$r=n-1-\delta(G)$.

\begin{lemma}\label{long}
Let $G$ be an oriented graph of order $n=p+q+3$ with
$\delta^+\ge p$ and $\delta^-\ge q$, where $p,q\ge3$ are integers.
Then $G$ contains a cycle of order at least $n-1$.
\end{lemma}
\begin{proof}
Let $P$ be a longest path with terminal vertex $v$.
Since $N_G^+(v)\subseteq V(P)$ and the predecessor of $v$
on $P$ is not an outneighbour of $v$, there is a cycle
of order at least $p+2$ formed by a suffix of $P$ and an
arc leaving $v$. Reversing all arcs gives a cycle of order
at least $q+2$. Suppose that a longest cycle $C$ of order
$m$ omits $s\ge2$ vertices. Let $S=V(G)\setminus V(C)$.
Then $s\le\min\{p,q\}+1<m$.

Suppose that $G[S]$ has an arc. Let $Q$ be an arbitrary
longest path of $G[S]$, with initial vertex $u$, terminal
vertex $v$ and $t\ge2$ vertices. By maximality of $Q$,
$N_S^-(u)\cup N_S^+(v)\subseteq V(Q)$.
Since $G$ is an oriented graph, $d_S^-(u),d_S^+(v)\le t-2$.
Thus $I=N_{V(C)}^-(u)$ and $O=N_{V(C)}^+(v)$ are nonempty.
Identify the vertices of $C$ with $\mathbb Z_m$ in cyclic
order. For every $i\in[t]$, $(I+i)\cap O=\varnothing$,
since otherwise replacing the interval of $C$ between
$a\in I$ and $a+i\in O$ by the path $aQ(a+i)$ gives a
longer cycle. For every $j\in[t-1]$ the set
$\bigcup_{i=1}^j(I+i)$ is nonempty and proper and at least
one additional vertex belongs to $I+j+1$. Hence
$|\bigcup_{i=1}^t(I+i)|\ge|I|+t-1$, giving
\[
 n+1-2t=p+q-2(t-2)\le|I|+|O|\le m-t+1=n-s-t+1 .
\]
Since $t\le s$, equality holds throughout, so $t=s$,
$d_S^-(u)=d_S^+(v)=s-2$ and $|I|=q-s+2$, $|O|=p-s+2$.
Equality in the growth estimate for the first two translates
implies that $I$ is a cyclic interval, and $O$ is the
complement of $\bigcup_{i=1}^t(I+i)$ in $V(C)$.

Next, $s=2$. If $S$ is independent, then $m\ge p+q=n-3$.
If $s=3$, each vertex $x\in S$ is adjacent to all vertices
of $C$ and has both an inneighbour and an outneighbour on $C$.
Thus there are consecutive vertices $a,b$ of $C$ such that
$ax,xb\in A(G)$, contradicting maximality of $C$.

Suppose that $G[S]$ contains an arc and $s\ge3$. By the
preceding argument, any longest path $Q$ of $G[S]$ has
order $s$ and the terminal vertex $v$ dominates all
vertices of $Q$ other than $v$ and the predecessor of $v$.
In particular $v$ dominates the initial vertex $u$ of $Q$,
so $Q$ closes into a cycle of $G[S]$. Deleting any arc
of this cycle gives a longest path of $G[S]$. Thus
$d_S^+(x)=d_S^-(x)=s-2$ for every $x\in S$, and
$2(s-2)\le s-1$. Hence $S$ is a directed triangle
$ww'w''w$.

In cyclic notation on $C$, let $a_w$ be the first vertex
of $I_w=N_{V(C)}^-(w)$, where $|I_w|=q-1$. Applying the
interval formula to the path $w'w''w$ gives that $N_{V(C)}^+(w)$
is the interval of $p-1$ consecutive vertices starting at $a_{w'}+q+2$.
It is disjoint from $I_w\cup(I_w+1)$,
since otherwise $G$ contains opposite arcs or $w$ can be
inserted into $C$. Thus this interval of $p-1$ consecutive
vertices lies within the $p$ positions beginning at
$a_w+q$. Hence $a_{w'}-a_w\in\{-2,-1\}$ in $\mathbb Z_m$.
The three cyclic differences sum to zero in $\mathbb Z_m$.
As $m=p+q\ge6$, this implies $p=q=3$ and all differences
equal $-2$. The vertex $w$ can now replace the vertex of
$C$ at position $a_w+2$, since $a_w+1\to w\to a_w+3$.
The omitted vertex at position $a_w+2$ and $w'$ both
dominate $w''$ (as $a_{w''}=a_w+2$). This contradicts the
fact proved above that every omitted set of size three
spanning an arc induces a directed triangle.

Thus $s=2$. Choose a longest cycle $C$ such that the two
vertices outside $C$ are adjacent if such a longest cycle
exists. The following constructions give a path
$R=v_1\ldots v_\ell$ and two vertex-disjoint paths $P,Q$
outside $R$ such that each initial vertex of $P,Q$ has
exactly the last $q$ vertices of $R$ as inneighbours on
$R$, and each terminal vertex has exactly the first $p$
vertices of $R$ as outneighbours on $R$.

If the two omitted vertices $x,y$ satisfy $xy\in A(G)$,
then by the interval formula, $C=abv_1\ldots v_\ell a$,
where $\ell=p+q-1$, $a,b$ are the two vertices immediately
after $I=N_{V(C)}^-(x)$, $I=\{v_{\ell-q+1},\ldots,v_\ell\}$
and $O=N_{V(C)}^+(y)=\{v_1,\ldots,v_p\}$. Replace $ab$ by
$xy$ on $C$. For the new omitted path $ab$, the entry
and exit intervals contain $v_\ell$ and $v_1$, respectively.
The first cannot contain $x$ and the second cannot contain
$y$, since on the new cycle either would give an exit at
distance at most two after an entry. Hence the entry
interval ends at $v_\ell$ and the exit interval starts at
$v_1$. Take $P=xy$ and $Q=ab$.

Otherwise $x,y$ are nonadjacent and both have at least
$p+q=m-1$ neighbours on $C$. Neither is adjacent to every
vertex of $C$, since otherwise the vertex can be inserted
into $C$. Hence each has exactly one nonneighbour on $C$.
Let $z$ be the nonneighbour of $x$. Along $C-z$ the $p$
outneighbours of $x$ precede the $q$ inneighbours of $x$,
since there is no adjacent pair $a,b$ with $ax,xb\in A(G)$.
Thus $x$ can replace $z$ on $C$. By the choice of $C$,
$y$ is nonadjacent to $z$ as well. Consequently
$\{x,y,z\}$ is independent, and $x,y,z$ have the same
out- and inneighbourhoods on $C-z$ (apply the same argument
after replacing $z$ by $x$). Take $R=C-z$ with
$\ell=p+q$, $P=x$ and $Q=y$.

For every $i<p$ and $j>\ell-q+1$, $v_iv_j\notin A(G)$,
since otherwise
\[
 R[v_1,v_i]R[v_j,v_\ell]P R[v_{i+1},v_{j-1}]Qv_1
\]
is a directed cycle of order $n$ in the first case and
$n-1$ in the second. All the joining arcs exist by the
properties of $P,Q$, and $i+1\le p\le j-1$.
For $i<p$, no arc leaves $v_i$ to a vertex outside $R$:
$v_i$ cannot dominate either initial vertex of $P,Q$,
both terminal vertices dominate $v_i$, and in the
independent case $z$ also dominates $v_i$.
Thus every outneighbour of $v_i$ belongs to
$\{v_1,\ldots,v_p\}\setminus\{v_i\}$ or is $v_{\ell-q+1}$.
As there are at most $p$ such vertices and $d_G^+(v_i)\ge p$,
$v_i$ must dominate every vertex of
$\{v_1,\ldots,v_p\}\setminus\{v_i\}$. Since $p\ge3$,
this forces both $v_1v_2$ and $v_2v_1$ in $A(G)$,
a contradiction.
\end{proof}

\section{Inserting the last vertex at orders nine and ten}\label{finite}

\begin{proposition}\label{smallfinite}
For $3\le n\le10$, every oriented graph of order $n$ with
$\ds(G)\ge T(n)+1$ is Hamiltonian.
\end{proposition}
\begin{proof}
Since $2(n-1-r)\ge\ds(G)>(3n-4)/2$, $4r<n$.
Propositions~\ref{cutprop}(i) and~\ref{multipart} imply
that $G$ contains a Hamilton cycle if $r\le1$.
Thus assume $r=2$, $n\in\{9,10\}$ and
$\delta^+(G)+\delta^-(G)\ge n-3$. Since at least two
edges are missing, both minimum degrees are at most
$(\binom n2-2)/n$. Reversing all arcs if necessary, take $q=3$ and
$p=n-6\in\{3,4\}$. Then
\begin{equation}\label{orders}
 n=p+q+3,\qquad \delta^+(G)\ge p,\qquad
 \delta^-(G)\ge q .
\end{equation}

Suppose that $G$ contains no Hamilton cycle. Lemma~\ref{long}
gives a cycle $C$ with $V(C)=V(G)\setminus\{x\}$.
In the cyclic ordering of neighbours of $x$ on $C$,
every transition from an inneighbour to an outneighbour
of $x$ contains a nonempty interval of nonneighbours of
$x$, since otherwise $x$ can be inserted into $C$. Call
such an interval a gap. There are one or two gaps.

\casehead{A chord restriction}
For all distinct vertices $u,v,w\in V(C)$ occurring in this
cyclic order on $C$, the following implication holds, where
$y^+$ denotes the successor of $y$ on $C$:
\begin{equation}\label{skip}
 x\to u^+,\quad w\to x,\quad v\to w^+
       \quad\Longrightarrow\quad u\not\to v^+ .
\end{equation}
Indeed, if $uv^+\in A(G)$, then
$x\,C[u^+,v]\,C[w^+,u]\,C[v^+,w]\,x$ is a Hamilton cycle.
The vertex sets of the three intervals partition $V(C)$.

\casehead{One gap}
Suppose there is one gap. The case of a gap of size two
for $n=9$ is treated separately below. Starting at the final
vertex $z$ of the gap, write $C=zABz$, where
$A=a_1\ldots a_k$ and $B=b_1\ldots b_\ell$ are subpaths
with $xa_1\in A(G)$, $N_{V(C)}^+(x)\subseteq V(A)$ and
$N_{V(C)}^-(x)\subseteq V(B)$.

If $n=9$, take $k=4$. If $z$ is the only nonneighbour
of $x$, reversing all arcs if necessary gives $d_G^+(x)=4$.
If $x$ has a second nonneighbour, reversing all arcs if
necessary places that vertex among the four vertices
following $z$ on $C$ (the two directed distances on $C$
sum to eight). In either case the three vertices of $B$
dominate $x$. If $n=10$, take $k=4$ when the four vertices
immediately after $z$ are precisely $N_{V(C)}^+(x)$, including
the case of a gap of size two. Otherwise take $k=5$;
$V(A)$ contains five outneighbours or four outneighbours
and one nonneighbour of $x$.

Thus either $k=p+1,\ell=3$ or $k=\ell=p=4$. Choose
a 3-set $L\subseteq\{b^+:b\in N^-_{V(B)}(x)\}$. For $i\in[k]$, call $a_i$
active if $N^+_L(a_i)\ne\varnothing$. For $i<k$, call
$i$ exceptional if $x$ is nonadjacent to $a_{i+1}$.
There is at most one exceptional index, and none if $k=p$.
Let $a_0=z$ and $a_{k+1}=b_1$. By~\eqref{skip},
\[
 a_i\text{ active},\quad x\to a_h,\quad 1\le h\le i
       \quad\Longrightarrow\quad a_{h-1}\not\to a_{i+1}.
\]

\begin{claim}\label{active}
Among $a_1,\ldots,a_{k-1}$ at most one vertex is inactive.
Every inactive $a_i$ with $i\le k-2$ has exceptional index.
\end{claim}
\begin{proof}
For every inactive $a_i$, $N_G^+(a_i)\cap(\{x\}\cup L)
=\varnothing$. If $i\ge2$, then also $a_i a_{i-1}\notin A(G)$
and $a_{i-1}\notin L$. There are exactly $n-6=p$ possible
outneighbours of $a_i$, including $b_1$. By~\eqref{orders},
$a_i$ dominates all of them. Thus two nonconsecutive
inactive vertices after $a_1$ would dominate each other. If $2\le i<k$, $a_i$ is inactive and $i$ is not exceptional,
then $a_ib_1,xa_{i+1}\in A(G)$. By~\eqref{skip}, $a_k$ is
inactive, so $i=k-1$.

If $a_1$ is inactive, $a_1$ dominates all but at most one of
$V(C)\setminus(L\cup\{a_1\})$. If $xa_2\in A(G)$, then
$|N_G^+(a_1)\cap\{a_3,\ldots,a_k,b_1\}|\ge k-2\ge2$.
By~\eqref{skip}, the predecessors of these outneighbours
are inactive, and hence consist of two consecutive vertices. If the first is $a_2$, then $a_1a_3,a_3a_1\in A(G)$. Otherwise both predecessors dominate $a_1$, giving
two vertices of $V(C)\setminus(L\cup\{a_1\})$ that are not
outneighbours of $a_1$. Thus $1$ is exceptional.

If two vertices before $a_k$ are inactive, one has
nonexceptional index, forcing both $a_{k-1}$ and $a_k$
to be inactive. No third inactive vertex after $a_1$ is
possible, and $a_{k-1},a_k$ both dominate $a_1$, contradicting
the preceding bound if $a_1$ is inactive.
\end{proof}

\casehead{Forcing the last chords}
Suppose that $za_{d+1}\in A(G)$ for some $3\le d\le k$.
By~\eqref{skip}, $a_d$ is inactive, and hence $a_da_1\in A(G)$.
The arcs $a_da_1$ and $za_{d+1}$ together with the intervals
$C[a_1,a_d]$ and $C[a_{d+1},z]$ give two disjoint cycles.
Since $1,2<d$, $1,2\le k-2$ and at most one index is
exceptional, Claim~\ref{active} gives an active $a_i$ with
$i\in\{1,2\}$ and $xa_{i+1}\in A(G)$. Choose $b_j\in V(B)$
such that $b_jx,a_ib_j^+\in A(G)$.
Replace $a_ia_{i+1}$ and $b_jb_j^+$ by $a_ib_j^+$ and
$b_jxa_{i+1}$ to join the cycles through $x$.

Consequently $N_G^+(z)\subseteq\{a_1,a_2,a_3,b_2,\ldots,
b_{\ell-1}\}$. For $j\in\{2,3\}$, $za_j\in A(G)$ forces
$a_{j-1}$ to be inactive, and Claim~\ref{active} implies that
$j-1$ is exceptional. If $k=p$, then no such arc occurs
and $d_G^+(z)<p$. Thus $k=p+1$, $\ell=3$ and at most one
of $za_2,za_3$ occurs. Since $d_G^+(z)\ge p$, $p=3$,
$k=4$ and $zb_2\in A(G)$.

If $b_1z\in A(G)$, then replacing $b_1b_2$ by $b_1zb_2$
on the cycle $xABx$ gives a Hamilton cycle. Thus $z$ is
nonadjacent to $x$ and $b_1$, and $a_4z\in A(G)$. The arcs $b_3\to b_1$ and $b_1\to b_3$
give $xAzb_2b_3b_1x$ and $xAb_1b_3zb_2x$, respectively.
So $b_1$, which dominates $x,b_2$, must have three inneighbours
in $A$. One is $a_i$ for a nonexceptional $i<4$. By \eqref{skip}
with $u=a_i,v=a_4$, $a_4$ is inactive, contrary to $a_4\to z\in L$.

\casehead{A gap of size two at order nine}
Write $C=zwabcdefz$ with $x\to\{a,b,c\}$ and $\{d,e,f\}\to x$.
For $S=\{w,a,b\}$ and $T=\{e,f,z\}$, \eqref{skip} with middle
vertex $c$ gives $e(S,\{d\})=0$ or $e(\{c\},T)=0$. Reversing the
cycle to $wzfedcbaw$ and all arcs exchanges the alternatives.
Assume the first.

Since $d\to e,x$, the only possible inneighbours of $d$ are
$c,f,z$, and all three must dominate $d$. Each of $a,b$ has at most two outneighbours outside
$T$, so each dominates a vertex of $T$. Applying \eqref{skip} to $a$
excludes $wb$, and applying it to $b$ excludes $wc,ac$. Thus $w$ must dominate $a,e,f$.
The arc $cz$ would give the Hamilton cycle $xabczwfdex$, and $cw$
would give $xabcwefzdx$. Hence $w$ is nonadjacent to $x,c$, forcing
$b,d\to w$. The arc $ca$ now gives $xcabwfzdex$, so $c$ must
dominate $d,e,f$. Since $c$ is nonadjacent to $a,w$,
$z\to c$. The arc $ez$ gives $xabcezwfdx$. Thus only $f,a,b$ can
dominate $z$, and all three must do so. Now $xabzcdwefx$ is a
Hamilton cycle, a contradiction.

\casehead{Exchanging the omitted vertex}
Every cycle of order $n-1$ has two gaps of size one, so
either nonneighbour of the omitted vertex can be replaced by
that vertex. Let $F$ be the undirected graph on $V(G)$ whose
edges are the missing edges of $G$, and let $K$ be the
component of $F$ containing $x$. By successively exchanging
vertices along a path in $K$, each vertex of $K$ can be omitted
by a cycle of order $n-1$. Thus every vertex of $K$ has
degree two in $F$, and $K$ is a cycle. Let $k=|V(K)|$ and
label the vertices of $K$ by $\mathbb Z_k$ in cyclic order.

Mark the $k-1$ positions of the vertices of $K$ on $C$.
Whenever vertex $i$ is omitted, replace vertex $i+1$ by
$i$. After $k-1$ successive exchanges, each original vertex
at a marked position has been replaced by the vertex with
label one less. Repeating this operation places every
vertex of $K$ at every marked position.

An unmarked vertex succeeding a marked position receives
an arc from every vertex of $K$, and an unmarked vertex
preceding a marked position dominates every vertex of $K$.
If $k<n$, there exists an unmarked vertex of the first
kind, with indegree at most $n-1-p=5$. Thus $k\le5$.
If $k=n$, then $n=9$, since $n=10$ permits at most
$\binom{10}2-10p=5$ missing edges.

Suppose two marks are consecutive. Their forward label difference
changes by $\pm1$ the first time either occupant changes. Thus two
differences $d,d+1$ occur, with $1\le d\le k-2$ since zero is
impossible. Starting blocks at each occurrence preserves the
difference and runs through all labels at the first mark. This forces
\[
 i\to i+d,\qquad i\to i+d+1\qquad (i\bmod k).
\]
If $k=n=9$, one of $d,d+1$ is coprime to nine, so the
corresponding arcs form a Hamilton cycle. If $k\le5$, both
differences belong to $\{2,\ldots,k-2\}$ by the definition
of $F$. Hence $k=5$ and $d=2$, and the two differences
give opposite arcs, a contradiction.

A single unmarked vertex between two marked positions would
both dominate and be dominated by every vertex of $V(K)$,
a contradiction. Hence $3(k-1)\le n-1$ and $k\le4$.
If $k=4$, equality forces $n=10$ and three common
outneighbours and three common inneighbours of $V(K)$.
Every vertex of $V(K)$ then has exactly three outneighbours
outside $V(K)$. By $\delta^+(G)\ge4$, every vertex of
$G[V(K)]$ needs an outneighbour in $V(K)$. But $K$ is a
4-cycle in the graph of missing edges, so $G[V(K)]$ has
only $\binom42-4=2$ arcs, a contradiction. Therefore
$k=3$ and $V(K)$ is independent in $G$.

\casehead{Order nine}
Let $S$ and $T$ consist of the successors and predecessors,
respectively, of the two marked positions. Then
$|S|=|T|=2$ and $T\to V(K)\to S$. Since $K$ is a component
of the graph of missing edges, each vertex of $V(K)$ has
degree six in $G$, and hence outdegree and indegree both
three. Thus each vertex of $V(K)$ dominates exactly one
of the two remaining vertices $a,b$.

If one of $a,b$ is dominated by all three, call it $a$ and let
$U=S\cup\{a\}$ and $W=T\cup\{b\}$.
Then $W\to V(K)\to U$. Every vertex of $U$ sends an arc to $W$
and each of $W$ receives one by~\eqref{orders}. Any two in $U$
send at least three arcs to $W$ since at most three are internal.
By Lemma~\ref{hall}, there is a perfect matching
$\{u_iw_i:i\in[3]\}$ from $U$ to $W$. Write
$V(K)=\{x_1,x_2,x_3\}$. Since $W\to V(K)\to U$,
$x_1u_1w_1x_2u_2w_2x_3u_3w_3x_1$ is a Hamilton cycle.

Otherwise label $V(K)=\{x,y,z\}$ and interchange $a,b$ if
necessary so that $\{x,y\}\to a\to z\to b\to\{x,y\}$. Name $S=\{s,s'\}$, $T=\{t,t'\}$ so
\[
 s'\to t',\qquad s\to u,\qquad v\to t
      \quad\text{for some }u,v\in\{a,b\}.
\]
Indeed choose $s$ with no outneighbour in $S$ and $t$ with no
inneighbour in $T$. The degree bounds give $u,v$. If $s'\not\to t'$,
then $s'$ also dominates one of $a,b$ and $t'$ receives from one
of them. Any arc from $S$ to $T$ can then be chosen as $s't'$.
One exists since at most five arcs from $S$ end in $S\cup\{a,b\}$.
Each choice gives a Hamilton cycle as follows.
\[
\begin{array}{c|cc}
 & v=a & v=b\\ \hline
 u=a & zbxsatys't'z & zbtxs't'ysaz\\
 u=b & xatzsbys't'x & xazsbtys't'x
\end{array}
\]

\casehead{Order ten}
Of the at most five missing edges, three lie in $K$ and none
joins $V(K)$ to $V(G)\setminus V(K)$. If the remaining
missing edges are disjoint, let $H=G$. Otherwise these
two missing edges share one endpoint; let $u,v$ be their
other endpoints, labelled so that $uv\in A(G)$, and
let $H=G-uv$. In this case $G$ has $\binom{10}2-5=40$ arcs,
so every vertex has outdegree exactly four. Since $v$
has exactly one nonneighbour, $d_G^-(v)=4$. Hence
$d_H^+(u)=d_H^-(v)=3$.

Now the missing edges of $H$ form disjoint triangles and single
edges. Thus $H$ is an orientation of a complete multipartite graph,
$\delta(H)\ge7$ and $\delta^0(H)\ge3$. Since $\delta^+(H)+\delta^-(H)\ge6>10/2-1$,
\eqref{separator} with $Z=\varnothing$ implies that $H$ is strong. As $\ds(H)\ge13=T(10)$,
Proposition~\ref{cutprop}(ii) gives a cycle factor and
Proposition~\ref{multipart} a Hamilton cycle, a contradiction.
\end{proof}

\section*{Declaration of generative AI assistance}
ChatGPT was used to assist in the development and
verification of mathematical arguments, the checking of
references and small instances, and the preparation and
revision of the manuscript and figures.

\end{document}